\documentclass[11pt,reqno]{amsart}
\usepackage[a4paper,left=27mm,right=27mm,top=24mm,bottom=25mm]{geometry}
\usepackage{amsmath,amssymb,amsthm,mathtools}
\usepackage[T1]{fontenc}
\usepackage{lmodern}
\usepackage[expansion=false]{microtype}
\usepackage[hidelinks]{hyperref}
\allowdisplaybreaks[2]
\numberwithin{equation}{section}
\newtheorem{theorem}{Theorem}[section]
\newtheorem{lemma}[theorem]{Lemma}
\newtheorem{proposition}[theorem]{Proposition}

\newcommand{\R}{\mathbb R}
\newcommand{\Sph}{\mathbb S}
\newcommand{\Hd}{\dim_{\mathrm H}}
\newcommand{\Kmax}{\mathcal K}
\newcommand{\one}{\mathbf 1}
\newcommand{\norm}[1]{\lVert #1\rVert}
\newcommand{\dd}{\,\mathrm d}
\title[Curved Kakeya and Nikod\'ym sets]{Curved Kakeya and Nikod\'ym Sets\\ under Bourgain's Condition}
 \author{Yuming He}
\address{Institute of Applied Physics and Computational Mathematics, Beijing, 100088, PR China}
\email{heyuming25@gscaep.ac.cn}

\author{Changbiao Jian}
\address{School of Mathematics and Statistics, Guangxi Normal University, Guilin, Guangxi 541004, PR China}
\email{cbjian@mailbox.gxnu.edu.cn
}
\date{}
\hypersetup{pdftitle={Curved Kakeya and Nikod\'ym Sets under Bourgain\textquoteright s Condition},
 pdfkeywords={Bourgain's condition, curved Kakeya sets, Nikod\'ym sets, polynomial lifting}}
\subjclass[2020]{42B20, 28A78, 53A20}
\keywords{Curved Kakeya and Nikod\'ym sets, Bourgain's condition, H\"ormander-type oscillatory integrals, polynomial lifting, Kakeya--Nikod\'ym duality}
\begin{document}
\begin{abstract}
We prove that curved Kakeya and Nikod\'ym sets in $\R^n$, $n\ge3$,
have Hausdorff dimension $n$ for every smooth H\"ormander-type phase
satisfying Bourgain's condition. We deduce the Nikod\'ym result by showing that Bourgain's condition
is preserved when the point of intersection with a transversal
is taken as direction.
\end{abstract}
\maketitle

\section{Introduction}

A Kakeya set in $\R^n$ contains a unit line segment in every direction.
What happens if we replace the lines by the curves associated with a
H\"ormander-type
oscillatory integral? In a well-known example of Bourgain
\cite{Bourgain} in $\R^3$, one can choose a curve in every direction
so that their union lies on a single surface. Yet a single change of
variables takes \emph{all} the curves of the family to straight lines.
What happens to their directions?

In this article, under Bourgain's condition, we will prove that the union of any
family of arcs whose directions form a set of positive outer measure
has full Hausdorff dimension. We also prove the corresponding
Nikod\'ym theorem, in which one prescribes a point on the curve.
After restricting the prescribed points to a transversal, we
can use them as direction parameters for a new phase which still
satisfies Bourgain's condition.

\theoremstyle{definition}
\newtheorem{definition}{Definition}
\theoremstyle{plain}

\subsection{The curves associated with a phase function}
Let $n\ge3$, $m=n-1$, and let $\phi$ be a smooth real-valued function
on an open set $\mathcal O\subset\R^n\times\R^m$. We write $z$ for the
variable in $\R^n$ and $y$ for the variable in $\R^m$. Consider the
oscillatory integral operator
\begin{equation}\label{eq:operator}
 T_R f(z)=\int_{\R^m} e^{iR\phi(z,y)}a(z,y)f(y)\dd y,
 \qquad a\in C_c^\infty(\mathcal O),\quad R\ge1.
\end{equation}
To see which curves arise here, take $f(y)=e^{-iR w\cdot y}g(y)$,
where $g$ is supported near $y_0$. The combined phase
$\phi(z,y)-w\cdot y$ is stationary at $y_0$ precisely when $\nabla_y\phi(z,y_0)=w$.
Varying the frequency $y_0$ and the modulation $w$ gives the family
of curves we shall study.

Define
\[
 v=\nabla_y\phi,\qquad H=\nabla_y^2\phi,\qquad
 G=\bigwedge_{j=1}^m\nabla_z\partial_{y_j}\phi,\qquad
 \mathcal G=G\cdot\nabla_z.
\]
We identify the exterior product with a vector in $\R^n$ by Hodge
duality. The operator $\mathcal G$ acts with $y$ held fixed.

\begin{definition}\label{def:hor}
We say that $\phi$ is of \emph{H\"ormander type} if at each
$(z,y)\in\mathcal O$ we have
\begin{equation}\label{eq:hor}\tag{H}
 \operatorname{rank}D_zv(z,y)=m
 \qquad\text{and}\qquad
 \det\big(\mathcal GH(z,y)\big)\ne0.
\end{equation}
\end{definition}

For each fixed $z$, the rank condition says that the map
$y\mapsto\nabla_z\phi(z,y)$ parametrises an immersed hypersurface
in $\R^n$ with normal vector $G(z,y)$.

To interpret the curvature condition, keep this normal fixed
at $y$ and differentiate the parametrisation in the frequency
variable. The resulting matrix is
\[
 \left.\nabla_\eta^2
 \langle\nabla_z\phi(z,\eta),G(z,y)\rangle\right|_{\eta=y}
 =\mathcal GH(z,y).
\]
Up to a nonzero scalar this is the second fundamental form.
The second condition in \eqref{eq:hor} therefore says that the
Gaussian curvature is nonzero. We impose no restriction on the
signature of the second fundamental form.

\begin{definition}\label{def:curves}
For $y,w\in\R^m$, set
\begin{equation}\label{eq:curve}
 \gamma_{y,w}=\{z\in\R^n:(z,y)\in\mathcal O,\ v(z,y)=w\}.
\end{equation}
We call $y$ the \emph{direction} and $w$ the \emph{centre}. A
$\phi$-curve is a local component of \eqref{eq:curve}.
An arc will always mean the image of a nondegenerate interval
under a regular local parametrisation of such a curve.
\end{definition}

By \eqref{eq:hor}, the level sets in \eqref{eq:curve} are locally
smooth curves with tangent space $\ker D_zv(z,y)=\R G(z,y)$.
For the model phase, with $z=(x,t)\in\R^m\times\R$,
\begin{equation}\label{eq:flat}
 \phi(x,t,y)=x\cdot y-\tfrac12t|y|^2,\qquad
 \gamma_{y,w}=\{(w+ty,t):t\in\R\}.
\end{equation}
Here $y$ is the slope and $w$ the intercept at $t=0$. In general
the tangent can vary along the curve, while the parameter $y$
remains fixed.

\begin{definition}\label{def:kakeya}
Let $D\subset\R^m$. A set $E\subset\R^n$ is a \emph{$\phi$-Kakeya
set for $D$} if, for every $y\in D$, there is a
$w\in\R^m$ such that $E$ contains an arc of $\gamma_{y,w}$.
\end{definition}

The usual local formulation takes $D$ to be a ball and the curves
to be graphs over a common time interval. Here the interval may
depend on $y$. We write $|\,\cdot\,|^*$ for Lebesgue outer measure
in the relevant Euclidean space and $\Hd$ for Hausdorff dimension.

\subsection{Kakeya compression and Bourgain's condition}\label{subsec:compression}
Consider Bourgain's phase in dimension three \cite{Bourgain},
\begin{equation}\label{eq:compression}
 \phi(x,t,y)=x_1y_1+x_2y_2+t y_1y_2+\tfrac12t^2y_1^2 .
\end{equation}
The corresponding curves are
\[
 x_1=w_1-ty_2-t^2y_1,\qquad x_2=w_2-ty_1 .
\]
For each $y=(y_1,y_2)$ choose $w=(0,-y_2)$. Then $x_1=tx_2$
identically in $t$. Thus the surface $x_1=tx_2$ contains a curve
in every direction. This is a standard example of \emph{Kakeya compression}.

Now apply the change of variables $(x_1,x_2,t)\mapsto(x_1-tx_2,x_2,t)$.
For \emph{arbitrary} $y,w$ we obtain the line
\[
 \big(w_1-t(y_2+w_2),\,w_2-ty_1,\,t\big).
\]
Its slope depends on the choice of centre. For the curves we have
just selected, the slopes are $(0,-y_1)$, a one-dimensional family.
The freedom to choose $w$ has cost us an entire direction parameter.
See also \cite[\S2.4]{GGNSZ}.

For \eqref{eq:compression}, $D_xv$ is the identity and $H$ depends
only on $t$. Along each curve we have
\[
 H(t)=\begin{pmatrix}t^2&t\\t&0\end{pmatrix},\qquad
 H'(t)=\begin{pmatrix}2t&1\\1&0\end{pmatrix},\qquad
 H''(t)=\begin{pmatrix}2&0\\0&0\end{pmatrix}.
\]
In particular $\det H'(t)=-1$, so \eqref{eq:hor} holds.
But $H''(t)$ is never a multiple of $H'(t)$. For the straight
lines in \eqref{eq:flat}, on the other hand, $H(t)=-tI_m$.
The following condition singles out this latter behaviour, allowing
a change of parameter along each curve.

\begin{definition}\label{def:bourgain}
A phase of H\"ormander type satisfies \emph{Bourgain's condition}
if there is a smooth scalar function $\lambda$ on $\mathcal O$ such that
\begin{equation}\label{eq:bourgain}\tag{B}
 \mathcal G^2 H=\lambda\,\mathcal GH .
\end{equation}
Here $\mathcal G^2H=\mathcal G(\mathcal GH)$, with the same
$\lambda$ for all entries of the matrix.
\end{definition}

Equivalently, along each sufficiently short arc of $\gamma_{y,w}$,
the Hessian $H$ traces an affine line in the space of symmetric
matrices. Indeed, \eqref{eq:bourgain} says that its velocity changes
only by a scalar factor. Integrating along the curve gives
\[
 H(z,y)=A(w,y)+c(z,y)B(w,y),\qquad w=v(z,y),
\]
where $B$ is invertible and $\mathcal Gc\ne0$ by \eqref{eq:hor}.
Conversely, differentiating this identity twice along the curve
gives \eqref{eq:bourgain}. We shall use $c$ as a parameter in both
parts of the proof. Our first result is the following.

\begin{theorem}\label{thm:main}
Let $n\ge3$ and let $\phi$ be a smooth phase satisfying
\eqref{eq:hor} and \eqref{eq:bourgain}. If $D\subset\R^{n-1}$ has
$|D|^*>0$, then every $\phi$-Kakeya set $E$ for $D$ satisfies $\Hd E=n$.
\end{theorem}

This proves the Hausdorff dimension conjecture formulated by
Nadjimzadah \cite[Conjecture~1.7]{NadSticky} for nontrivial arcs.
Neither compactness of $E$ nor measurability of the choice of
centres is required. The freedom to take $D$ of positive outer
measure will be useful in the Nikod\'ym problem.

\subsection{The Nikod\'ym problem}
For the lines in \eqref{eq:flat}, prescribing the direction $y$
leaves one free to choose the intercept $w$. If we prescribe a point
$(x_0,t_0)$ instead, we are free to choose $y$, and then
$w=x_0-t_0y$. For a general phase the corresponding relation is
$w=v(z_0,y)$.

\begin{definition}\label{def:nikodym}
A set $E\subset\R^n$ is a \emph{$\phi$-Nikod\'ym set} if there
is a set $S\subset\R^n$ with $|S|^*>0$ such that for each
$z_0\in S$ there is an arc $\gamma$ of a $\phi$-curve with
\[
 z_0\in\gamma,\qquad \gamma\setminus\{z_0\}\subset E .
\]
We call the points of $S$ the \emph{base points}. The point $z_0$
may be an endpoint of $\gamma$.
\end{definition}

There is a distinction here between prescribing a point and
prescribing the centre $w$. The latter convention occurs, for
instance, in the Nikod\'ym maximal operator of Chen et al.\
\cite[\S1.2]{CGG}. Adding a function of $y$ alone to $\phi$
leaves the paths and their directions unchanged, but can change
the problem with prescribed centres. Indeed, take
\[
 \phi(x,t,y)=x\cdot y-\tfrac12t|y|^2+y_1y_2
 \qquad (n=3).
\]
This phase still satisfies \eqref{eq:hor} and \eqref{eq:bourgain}.
Its curves are the lines $x=w-(y_2,y_1)+ty$. For every $w$,
choosing $y=(w_2,0)$ gives the line $(w_1+tw_2,0,t)$.
Thus the plane $x_2=0$ contains a line for every centre.
For related questions concerning parabolas, see
\cite[\S3]{Wisewell} and \cite[\S2.4]{GGNSZ}.

For lines, the reduction to Kakeya is particularly simple.
Consider base points on a common slice, say $t=0$. Off this
slice the projective transformation
\[
 (x,t)\longmapsto (x/t,1/t)
\]
takes a line $x=a+ty$ through $(a,0)$ to a line $X=y+sa$ in
the new variables $(X,s)$. Its slope is precisely $a$. Our second result gives a version of this
change of direction for curved families.

\begin{theorem}\label{prop:dual}
Let $\phi$ satisfy \eqref{eq:hor} and \eqref{eq:bourgain}, and
let a smooth hypersurface $\Sigma$ meet a $\phi$-curve transversely
at $z_0$. Write $\zeta(a)$ for a local parametrisation of $\Sigma$
near $z_0$. Near any other sufficiently close point of the curve
there is a smooth phase $\psi(z,a)$ satisfying \eqref{eq:hor} and
\eqref{eq:bourgain} such that the $\psi$-curves of direction $a$
are precisely the nearby $\phi$-curves passing through $\zeta(a)$,
restricted to this neighbourhood.

Consequently, if a lower bound $\Hd E\ge b$ holds for the Kakeya
sets of Theorem~\ref{thm:main} for \emph{every} such phase in
dimension $n$, then it holds for every $\phi$-Nikod\'ym set in
that dimension.
\end{theorem}

To construct $\psi$, observe that a curve of direction $y$ passes
through $\zeta(a)$ and $z$ precisely when
$\nabla_y(\phi(z,y)-\phi(\zeta(a),y))=0$. We take $\psi(z,a)$ to be
the critical value of this difference. If $c$ vanishes at the
intersection with $\Sigma$, the new Hessian has affine parameter
$1/c$, just as $s=1/t$ for lines. Section~\ref{sec:dual} proves
this assertion and justifies slicing when $S$ need not be measurable.
The resulting direction set has positive measure but need not
contain a ball.

\subsection{Previous work}

\noindent\emph{Oscillatory integrals and compression.}
H\"ormander \cite{Hor} asked whether, under \eqref{eq:hor}, the
operator \eqref{eq:operator} satisfies
\begin{equation}\label{eq:restriction}
 \norm{T_R f}_{L^q(\R^n)}
 \lesssim_{\phi,a,q} R^{-n/q}\norm{f}_{L^\infty(\R^m)}
 \qquad\text{for every }q>\frac{2n}{n-1}.
\end{equation}
For \eqref{eq:flat} this is the range predicted by the restriction
conjecture for the paraboloid. Bourgain \cite{Bourgain} showed
that for \eqref{eq:compression} the estimate can fail for every
$q<4$, whereas the predicted threshold in dimension three is $3$.
Indeed, by choosing the modulations as in
Section~\ref{subsec:compression}, one can concentrate the wave
packets from all directions near the same surface.

Wisewell \cite{Wisewell} developed the associated Kakeya theory for
curves. For general H\"ormander phases the sharp universal lower
bound for the Hausdorff dimension is $\lceil(n+1)/2\rceil$.
Wisewell proved the bound $(n+1)/2$ and Bourgain and Guth
\cite{BG} raised it to $(n+2)/2$ in even dimensions. Compression can
occur even for positive definite phases, as the examples in
\cite{BG,GHI} illustrate.

One can ask how often the worst compression occurs. Chen, Gan,
Guo, Hickman, Iliopoulou and Wright \cite{CGG} studied real analytic
translation-invariant phases $\phi(x,t,y)=x\cdot y+h(t,y)$.
Under a non-compression hypothesis they obtained a strict
improvement over the universal bound in odd dimensions.
For an open class of smooth translation-invariant phases
of indefinite signature in $\R^3$, Nadjimzadah
\cite[Theorem~1]{NadNew} combined the hairbrush argument with an
estimate for three-parameter families of curves to obtain
$\Hd E\ge(13-\sqrt{13})/4$. In a different direction, Guo, Liu and Xi
\cite[Theorem~1.1]{GuoLX} extended the finite order of contact
condition of Dai, Gong, Guo and Zhang \cite{DGGZ} to higher
dimensions. For each odd $n\ge3$ they proved a bound
$(n+1)/2+d_n$, with $d_n>0$, on an open dense set of H\"ormander
phases. In dimension three they obtained $2+1/7$.

\smallskip
\noindent\emph{The role of Bourgain's condition.}
A different question is which phases exhibit the full range of
estimates \eqref{eq:restriction}. Guo, Wang and Zhang \cite{GWZ}
showed that failure of \eqref{eq:bourgain} at a point obstructs
this range for operators localised near that point. They conjectured
that \eqref{eq:bourgain} everywhere is sufficient. The usual randomisation
argument would then give the full Hausdorff dimension of curved
Kakeya sets \cite[\S1.1]{NadSticky}.

Guo, Wang and Zhang \cite{GWZ} proved the polynomial Wolff axioms
for these tubes under \eqref{eq:bourgain}. These axioms bound the number of tubes
with separated directions that can lie in a semialgebraic set of
given volume and bounded complexity. As explained in
\cite[\S2.1]{DGGZ}, they allow one to apply the polynomial
partitioning argument of Hickman, Rogers and Zhang \cite{HRZ}.
In dimension three this gives $\Hd E\ge7/3$
\cite[\S1.3]{GGNSZ}.

For some families one can pass directly to the Euclidean problem.
Gao, Liu and Xi \cite{GaoLX} proved that a translation-invariant
phase satisfying \eqref{eq:bourgain} can be put in the form
\[
 x\cdot y+t h_1(y)+h_2(y)+h_3(t),\qquad
 \det\nabla^2h_1(y)\ne0,
\]
by a local change of the space variables. The new slope $-\nabla h_1(y)$ is independent of $w$
and determines $y$ locally. Thus, however the centres are chosen,
the slopes still fill an open set when $y$ ranges over a ball.

There is a parallel history for Nikod\'ym sets on Riemannian
manifolds, where the curves are geodesics. Minicozzi and Sogge
\cite{MS} gave examples of compression on general manifolds.
For manifolds of constant sectional curvature, Sogge \cite{Sog}
in dimension three and Xi \cite{Xi} in higher dimensions obtained
the bound $(n+2)/2$. Dai, Gong, Guo and Zhang \cite{DGGZ} showed that for
real analytic metrics Bourgain's condition for the reduced distance
phases characterises constant sectional curvature. Their argument
in \cite[\S5.3]{DGGZ} uses a slice of the set of base points.
Gao, Liu and Xi \cite{GaoLX} reduced the constant curvature
Nikod\'ym problem to the Euclidean Kakeya problem. Their formulation
allows a geodesic to meet the set in a large proportion of its
length. Definition~\ref{def:nikodym} uses a punctured arc.

\smallskip
\noindent\emph{Straightening and lifting.}
For general phases satisfying \eqref{eq:bourgain}, Nadjimzadah
\cite[Theorem~1.23]{NadSticky} reduced the discretised sticky
Kakeya problem to its Euclidean counterpart in the same dimension.
In the set formulation, stickiness means that the curves witnessing
the Kakeya property can be chosen to form a family of packing
dimension $n-1$ in curve space. The same paper gives examples in
every dimension $n\ge3$ for which no local diffeomorphism takes the
whole family to lines \cite[Proposition~1.25]{NadSticky}.
Guo, Guth, Nadjimzadah, Shen and Zhang \cite[Theorem~1.33]{GGNSZ}
studied this obstruction through the geometry of paths. In dimension
three they characterised local straightening by a totally geodesic
condition. Under this additional hypothesis, they showed
that families satisfying \eqref{eq:bourgain} reduce to line
families of Bochner--Riesz type.
Nadjimzadah \cite{NadLift} realised certain polynomial curves as
projections of families of lines in higher dimensions. He also
lifted the example of \cite[Example~1.24]{NadSticky} to lines in
$\R^{2n}$, even though no change of coordinates straightens its
curves in $\R^n$.

\section{Changing the direction parameter}\label{sec:dual}

By \eqref{eq:hor} we can write $z=(x,t)$ with $D_xv$ invertible.
Use $(w,t,y)=(v(z,y),t,y)$ as coordinates. Since $w,y$ are fixed
along $\gamma_{y,w}$, we have $\mathcal G=g\partial_t$ with $g\ne0$.
Thus \eqref{eq:bourgain} gives $\partial_t^2 H=b\partial_t H$
for a smooth scalar $b$. Integrating with $w,y$ fixed as in
\cite[Proposition~1.13]{NadSticky}, we obtain
\begin{equation}\label{eq:affine}
 H(z,y)=A(w,y)+c(z,y)B(w,y),\qquad w=v(z,y),
\end{equation}
where $A=H|_{t=t_0}$ and $B=\partial_tH|_{t=t_0}$ are smooth
symmetric matrices and $B$ is invertible by \eqref{eq:hor}.
Here $t_0$ is fixed and $c$ is determined by
\[
 c|_{t=t_0}=0,\qquad
 \partial_tc=\exp\left(\int_{t_0}^t b(w,u,y)\dd u\right)>0.
\]
In particular, $\mathcal Gc=g\partial_tc\ne0$.

\begin{proof}[Proof of Theorem~\ref{prop:dual}]
Write $z_0=\zeta(a)$ in local coordinates $a\in\R^m$ on $\Sigma$. Set
\[
 \phi_0(a,y)=\phi(\zeta(a),y),\qquad
 v_0=\nabla_y\phi_0,\qquad C=D_av_0.
\]
Since $\ker D_zv(z_0,y)$ is transverse to $\Sigma$, the matrix
$C=D_zv(z_0,y)D_a\zeta(a)$ is invertible.

A curve of direction $y$ passes through $z_0$ and $z$ precisely
when $v(z,y)=v_0(a,y)$, i.e., when $y$ is a critical point of
$\phi(z,y)-\phi_0(a,y)$. Applying \eqref{eq:affine} at both
points with $w=v_0(a,y)$, we obtain the Hessian in $y$
\begin{equation}\label{eq:diff}
 K=H(z,y)-H(z_0,y)
   =\big(c(z,y)-c(z_0,y)\big)B(w,y).
\end{equation}
For $z\ne z_0$, strict monotonicity of $c$ along the curve gives
$\det K\ne0$. By the implicit function theorem we can solve for
$y=Y(z,a)$ locally. Set
\begin{equation}\label{eq:critical}
 \psi(z,a)=\phi(z,Y(z,a))-\phi_0(a,Y(z,a)).
\end{equation}
Differentiating \eqref{eq:critical} and the identity $v(z,Y)=v_0(a,Y)$,
we obtain, with $y=Y(z,a)$ on the right,
\[
 \nabla_a\psi=-\nabla_a\phi_0,\qquad
 D_zY=-K^{-1}D_zv,\qquad D_aY=K^{-1}C.
\]
Since $D_y\nabla_a\phi_0=C^{\mathsf T}$ is invertible, $a$ and
$\nabla_a\psi$ determine $y$ locally. Thus the $\psi$-curves of
direction $a$ are precisely the $\phi$-curves through $\zeta(a)$.
Moreover $D_z\nabla_a\psi=C^{\mathsf T}K^{-1}D_zv$
has rank $m$, with associated vector field
$\det(C^{\mathsf T}K^{-1})G(z,Y(z,a))$. A second differentiation
in $a$ gives
\begin{equation}\label{eq:reciprocal}
 \nabla_a^2\psi=-\nabla_a^2\phi_0-
 \frac{C^{\mathsf T}B(w,y)^{-1}C}{c(z,y)-c(z_0,y)}.
\end{equation}
On each $\psi$-curve, $a,y,w$ are constant. The only factor
in \eqref{eq:reciprocal} which varies is $(c(z,y)-c(z_0,y))^{-1}$,
whose derivative along the curve is nonzero. Thus the first
tangential derivative of $\nabla_a^2\psi$ is a nonzero multiple
of the invertible matrix $C^{\mathsf T}B^{-1}C$, and the second
is a multiple of the first. This proves \eqref{eq:hor} and
\eqref{eq:bourgain} for $\psi$. For $\phi=x\cdot y-t|y|^2/2$
and $\zeta(a)=(a,0)$ we obtain $Y=(x-a)/t$ and $\psi=|x-a|^2/(2t)$.

Suppose now that $E$ is a $\phi$-Nikod\'ym set with base points
$S$ and $\Hd E<\alpha<b$. Take a sequence of countable covers
of $E$ by open balls with mesh and total $\alpha$-cost tending
to zero. Intersecting their unions gives a $G_\delta$ set
$F\supset E$ with $\mathcal H^\alpha(F)=0$.

Since $S$ need not be measurable, we cover it by countably many
measurable sets. Take a countable cover of the phase domain by
charts in which the curves are graphs $z=\gamma(y,w,t)$, $t\in I$.
For each chart and each nondegenerate closed interval $J\subset I$
with rational endpoints, take the set
\[
 \big\{\gamma(y,w,t_0):t_0\in I\setminus J,\quad
                     \gamma(y,w,J)\subset F\big\}.
\]
These sets cover $S$, since the given arc contains a subarc
missing the base point, even if the latter is an endpoint.
By compactness of $J$, the condition $\gamma(y,w,J)\subset U$
is open in $(y,w)$ for $U$ open. Thus $\gamma(y,w,J)\subset F$
is a Borel condition. Taking the image under
$(y,w,t_0)\mapsto\gamma(y,w,t_0)$ gives an analytic set, which
is Lebesgue measurable \cite[Theorem~21.10]{Kechris}.

One of these sets has positive measure. By Fubini's theorem,
some slice $t=t_0$ has positive $m$-dimensional measure. Let $t_1$ be
the midpoint of $J$. For each $\zeta(a)=(a,t_0)$ in this slice
choose $y,w$ as above and put $z=\gamma(y,w,t_1)$. The implicit
function theorem gives a branch $Y$ near each triple $(z,a,y)$.
Countably many such neighbourhoods suffice, so in one of them
the parameters $a$ have positive outer measure. Shortening each arc
about the chosen $z$ keeps it in this branch. Thus $F$ contains
a nontrivial arc of the phase \eqref{eq:critical} in every such
direction $a$. By hypothesis $\Hd F\ge b$, a contradiction.
\end{proof}

\section{Polynomial approximation on a fixed interval}

In the following lemma we take $y$-derivatives with $z$ fixed.
The case $r=1$ is \eqref{eq:affine}. For the induction we use
Tao's observation \cite[Appendix~C, (C.7)--(C.11)]{GGNSZ} that
$\partial_{y_j}c$ restricted to $\gamma_{y,w}$ is a polynomial
of degree at most two in $c$.

\begin{lemma}\label{lem:jets}
For each integer $r\ge1$ there is a polynomial $F_r(w,y,s)$
of degree at most $r$ in $s$, whose tensor coefficients depend
smoothly on $(w,y)$, such that
\begin{equation}\label{eq:jets}
 D_y^r v(z,y)=F_r(v(z,y),y,c(z,y)).
\end{equation}
\end{lemma}

\begin{proof}
Let $M(w,y,s)=A(w,y)+sB(w,y)$ and set
\[
 P_{ijk}=\left(\partial_{y_k}+
 \sum_{\ell=1}^m M_{\ell k}\partial_{w_\ell}\right)M_{ij}.
\]
Differentiating $H=M(v,y,c)$ and using $D_yv=H$, we obtain
\[
 \partial_{y_k}H_{ij}
 =P_{ijk}(v,y,c)+B_{ij}(v,y)\partial_{y_k}c.
\]
Interchanging $j,k$ and using the symmetry of $D_y^3\phi$, we get
\[
 B_{ij}\partial_{y_k}c-B_{ik}\partial_{y_j}c=P_{ikj}-P_{ijk}.
\]
Multiplying by $(B^{-1})_{ji}$ and summing over $i,j$ gives
\begin{equation}\label{eq:c}
 (m-1)\partial_{y_k}c=
 \sum_{i,j=1}^m(B^{-1})_{ji}(P_{ikj}-P_{ijk}).
\end{equation}
Since $M$ is affine in $s$, each $P_{ijk}$ has degree at most
two. As $m\ge2$, we may divide \eqref{eq:c} by $m-1$ and write
$\partial_{y_k}c=Q_k(v,y,c)$, where $\deg_s Q_k\le2$.
By the chain rule, $\partial_{y_k}F(v,y,c)$ is obtained by applying
\[
 \partial_{y_k}+\sum_{\ell=1}^m M_{\ell k}\partial_{w_\ell}
                 +Q_k\partial_s
\]
to $F(w,y,s)$ and setting $(w,s)=(v,c)$. Each of the three
terms raises the degree in $s$ by at most one. Starting with
$D_yv=M(v,y,c)$ proves the lemma by induction.
\end{proof}

Fix $(z_*,y_*)$ and write $z_*=(x_*,t_*)$ as in
Section~\ref{sec:dual}. Choose $t_0<t_*$ sufficiently close to
$t_*$ and normalise $c$ to vanish on $t=t_0$. Let $\zeta(a)=(a,t_0)$
and $v_0(a,y)=v(\zeta(a),y)$. Since $D_av_0$ is invertible,
we may use $a$ in place of $w$ and write
\begin{equation}\label{eq:graph}
 z=\Gamma(y,a,t)=(X(y,a,t),t),\qquad v(z,y)=v_0(a,y).
\end{equation}
Let $a_*$ satisfy $\Gamma(y_*,a_*,t_*)=z_*$. We extend the
curves to $t=t_0$ to define their intercepts. The arcs contained
in the Kakeya set need not meet this hyperplane.

\begin{proposition}\label{prop:poly}
There are bounded open boxes $Y,W$ about $y_*,a_*$, respectively, a
compact interval $I$ about $t_*$ with $\min I>t_0$, and a
neighbourhood $\Omega$ of $z_*$ containing
$\Gamma(\overline Y\times\overline W\times I)$ with the following property.

For every integer $k\ge2$ and $a_0\in\overline W$ there is a smooth
bi-Lipschitz change of coordinates $\Psi_{a_0}$ on $\Omega$ in
which the arcs \eqref{eq:graph} take the form $(L_{a_0}(y,a,s),s)$,
where $s$ ranges over a subinterval of a fixed compact interval
$J\subset(0,\infty)$ and $|\dd s/\dd t|\sim1$. For each $y,a$
one can choose $b_0,\ldots,b_{k-1}\in\R^m$ so that the polynomial
\begin{equation}\label{eq:approx}
 \mathcal P_{a_0}(y,a;s)=s^ky+\sum_{i=0}^{k-1}b_i(y,a,a_0)s^i
\end{equation}
satisfies, throughout this subinterval,
\[
 |L_{a_0}(y,a,s)-\mathcal P_{a_0}(y,a;s)|
 \lesssim_k |a-a_0|^{k+1}.
\]
The bounds on the coefficients and the bi-Lipschitz constants are uniform for fixed $k$.
\end{proposition}

\begin{proof}
Let $z_0=\zeta(a_0)$. As in Proposition~\ref{prop:dual}, write
$p=Y(z,a_0)$ for the direction of the curve through $z_0$ and $z$.
We take $s$ to be the parameter on this curve, so that
\begin{equation}\label{eq:coords}
 v(z,p)=v(z_0,p),\qquad s=c(z,p).
\end{equation}
By \eqref{eq:diff}, $D_zp$ has rank $m$ and $D_zp\,G(z,p)=0$.
Differentiating $s=c(z,p)$ in the direction $G(z,p)$ therefore
gives $\mathcal Gc(z,p)\ne0$. Thus $(p,s)$ are local coordinates.
Write $z=Z(p,s)$.

Since $c(z_0,p)=0$, the matrix $K$ in \eqref{eq:diff} at direction
$p$ is $sB(v(z_0,p),p)$. To remove the factor $s$, set
\begin{equation}\label{eq:R}
 R(y,p,s)=\frac{v(Z(p,s),y)-v(z_0,y)}s.
\end{equation}
Differentiating $R(y,y,s)=0$ and using \eqref{eq:diff} gives
\begin{equation}\label{eq:diag}
 D_pR(y,y,s)=-D_yR(y,y,s)=-B(v(z_0,y),y).
\end{equation}
In particular $D_pR$ is invertible on the diagonal. Let $p=P(y,u,s)$
solve $R(y,p,s)=u$ near $p=y$, so $P(y,0,s)=y$.

For $a_0=a_*$ we have $p=y_*$ on $\Gamma(y_*,a_*,t)$. At $t=t_*$
we thus have $s>0$ and $\dd s/\dd t\ne0$. Applying the inverse
and implicit function theorems with parameter $a_0$ and shrinking
$Y,W,I$, we can take a common compact interval $J\subset(0,\infty)$
containing all the $s$-ranges. For $s\in J$, $Z$ and $P$ are
defined for $p,y$ near $y_*$ and $u$ in a fixed ball about zero.
By continuity $|\dd s/\dd t|\sim1$ on all the arcs.

Differentiate \eqref{eq:R} in $y$ with $p,s$ fixed and then set
$p=y$. Since $v(Z(y,s),y)=v(z_0,y)$, it follows from
Lemma~\ref{lem:jets} that for $r\ge1$
\[
 D_y^rR(y,p,s)\big|_{p=y}
 =\frac{F_r(v(z_0,y),y,s)-F_r(v(z_0,y),y,0)}s .
\]
The two polynomials in the numerator have the same constant
term. Hence the quotient has degree at most $r-1$. To estimate
$D_p^rR$ on the diagonal, write
\[
 \partial_{p_i}=(\partial_{p_i}+\partial_{y_i})-\partial_{y_i}.
\]
Expand a product of $r$ such operators. Since they commute, we
can apply the derivatives $\partial_{p_i}+\partial_{y_i}$ last.
On the diagonal these differentiate only the coefficients.
A term with $h\ge1$ factors $-\partial_{y_i}$ has degree at most
$h-1\le r-1$. The remaining term vanishes since $R(y,y,s)=0$.

Let $C_j(y,s)=D_u^jP(y,0,s)$. We prove by induction that
$\deg_s C_j\le j-1$. By \eqref{eq:diag}, $C_1=(D_pR)^{-1}$
is independent of $s$. For $j\ge2$, take $j$ derivatives in $u$ of
$R(y,P(y,u,s),s)=u$ at zero. Apart from $D_pR\,C_j$, the terms have the form
\[
 D_p^rR(y,y,s)[C_{j_1},\ldots,C_{j_r}],
 \qquad r\ge2,\quad j_i\ge1,\quad \sum_i j_i=j.
\]
By induction each has degree at most $(r-1)+\sum_i(j_i-1)=j-1$.
Multiplying by $(D_pR)^{-1}$ leaves this bound unchanged.

Substituting \eqref{eq:graph} in \eqref{eq:R} gives
\[
 R(y,p,s)=\Delta/s,\qquad
 \Delta=v_0(a,y)-v_0(a_0,y).
\]
Here $\Delta$ is independent of $s$ and $|\Delta|\lesssim|a-a_0|$.
Shrink $W$ so that $\Delta/s$ lies in the ball above. Take
$\Psi_{a_0}(z)=(s^kp,s)$. The map $(p,s)\mapsto(s^kp,s)$ has
inverse $(x,s)\mapsto(s^{-k}x,s)$. Both have uniform Lipschitz
bounds on our chart for fixed $k$ since $\min J>0$. Expanding
$P$ at $u=0$ gives
\begin{equation}\label{eq:leading}
 \begin{split}
 L_{a_0}(y,a,s)&=s^kP(y,\Delta/s,s)\\
 &=s^ky+\sum_{j=1}^k\frac{s^{k-j}}{j!}C_j(y,s)[\Delta,\ldots,\Delta]
       +O_k(|a-a_0|^{k+1}).
 \end{split}
\end{equation}
The $j$th summand has degree at most $(k-j)+(j-1)=k-1$.
Hence the coefficient of $s^k$ is $y$. Compactness gives the uniform bounds.
\end{proof}

\section{Polynomial lifting and Hausdorff dimension}

Let $\Kmax_\delta^{(N)}f(\omega)$ be the supremum of the averages
of $|f|$ over tubes of length one and radius $\delta$ parallel to
$\omega\in\Sph^{N-1}$. We use the Euclidean Kakeya maximal estimate
\cite[Corollary~9.1]{OAI}
\begin{equation}\label{eq:KM}
 \norm{\Kmax_\delta^{(N)} f}_{L^N(\Sph^{N-1})}
 \lesssim_N [\log(2/\delta)]^{2(N-1)/N}\norm{f}_{L^N(\R^N)},
 \qquad 0<\delta\le1.
\end{equation}

Let $k\ge2$, $N=mk+1$, and fix a chart as in
Proposition~\ref{prop:poly}. We use the projection
$\Pi:\R^N\to\R^n$ of Nadjimzadah
\cite[Proposition~2.5(ii), (4.10)--(4.17)]{NadLift}, given by
\begin{equation}\label{eq:lift}
 \Pi(z_1,\ldots,z_k,s)=\left(\sum_{i=1}^k s^{i-1}z_i,s\right),
 \qquad z_i\in\R^m.
\end{equation}
Let $r_0=0$, $r_k=b_k$ and choose $r_1,\ldots,r_{k-1}\in\R^m$
arbitrarily. The line parametrised by
\begin{equation}\label{eq:line}
 z_i(s)=b_{i-1}-r_{i-1}+sr_i,\qquad 1\le i\le k,
\end{equation}
projects onto the graph of $\sum_{i=0}^k b_i s^i$. Indeed,
for $1\le i<k$ the term $s^i r_i$ from $s^{i-1}z_i$ cancels
with $-s^i r_i$ from $s^iz_{i+1}$ in \eqref{eq:lift}.
This uses only the coefficients of the polynomial. In particular,
we may lift \eqref{eq:approx} with $r_k=y$ without finding a
phase for the approximating family.

For an open set $U\subset\R^n$ and $\tau>0$, write
\[
 \mathcal D(U,\tau)=
 \{y\in Y:\text{ for some }a\in W,\
          |\{t\in I:\Gamma(y,a,t)\in U\}|>\tau\}.
\]

\begin{proposition}\label{prop:cover}
Let $U$ be a union of $M$ open balls of radii at most
$\delta$, $0<\delta\le1$. Then
\begin{equation}\label{eq:cover}
 |\mathcal D(U,\tau)|\lesssim_k
 \tau^{-N}[\log(2/\delta)]^{2(N-1)}M\delta^{n-m/(k+1)}.
\end{equation}
The constant may depend on $k$ and the choice of chart.
\end{proposition}

\begin{proof}
By Proposition~\ref{prop:poly} the error is $O_k(\delta)$ whenever
$|a-a_0|^{k+1}\le\delta$. We therefore subdivide $W$ into
$O_k(\delta^{-m/(k+1)})$ boxes of diameter at most $\delta^{1/(k+1)}$.
Fix one of these boxes and let $a_0$ be its centre. Write $D$ for
the directions in $\mathcal D(U,\tau)$ for which $a$ can be chosen
in this box. For any such $a$, the function
$y\mapsto\int_I\one_U(\Gamma(y,a,t))\dd t$ is lower semicontinuous
by Fatou's lemma. The strict inequality in the definition of
$\mathcal D(U,\tau)$ thus makes $D$ open.

For each $y\in D$ choose such an $a$ and let $S_y$ be the image of
$\{t\in I:\Gamma(y,a,t)\in U\}$ under $t\mapsto s$. Then
$|S_y|\gtrsim\tau$ since $|\dd s/\dd t|\sim1$. For $s\in S_y$
the point $(L_{a_0}(y,a,s),s)$ belongs to $\Psi_{a_0}(U\cap\Omega)$
and $|L_{a_0}(y,a,s)-\mathcal P_{a_0}(y,a;s)|\lesssim_k\delta$.

Let $V$ be the $C_k\delta$-neighbourhood of $\Psi_{a_0}(U\cap\Omega)$.
The Lipschitz bound for $\Psi_{a_0}$ gives $|V|\lesssim_k M\delta^n$.
Lift the polynomials by \eqref{eq:line} with
$r_1,\ldots,r_{k-1}\in[-1,1]^m$ and $r_k=y$. Since the coefficients
are bounded, a fixed box $\mathcal Q\subset\R^N$ contains all these
segments over $J$ and their horizontal $\delta$-neighbourhoods.
Set $\mathcal U=\mathcal Q\cap\Pi^{-1}(V)$. For fixed
$z_2,\ldots,z_k,s$ the first component of $\Pi$ is a translation
in $z_1$. Integrating first in $z_1$, we obtain
\begin{equation}\label{eq:fubini}
 |\mathcal U|\lesssim_k |V|\lesssim_k M\delta^n.
\end{equation}

For $s\in S_y$, $\Pi$ maps the horizontal $\delta$-ball about
the lifted line into $V$ if $C_k$ is sufficiently large, since
$\Pi$ is Lipschitz on $\mathcal Q$. The union of these balls lies in
$\mathcal U$ and has volume $\gtrsim_k |S_y|\delta^{N-1}$.
It can be covered by $O_k(1)$ unit tubes of radius $\delta$ along
the line. On one of them the average of $\one_{\mathcal U}$ is
therefore $\gtrsim_k\tau$. Thus
\[
 \Kmax_\delta^{(N)}\one_{\mathcal U}(\omega)\gtrsim_k\tau,\qquad
 \omega=\frac{(q,1)}{|(q,1)|},\qquad
 q\in[-1,1]^{m(k-1)}\times D.
\]
Since the set of slopes has measure $2^{m(k-1)}|D|$ and
$q\mapsto\omega$ is bi-Lipschitz on bounded sets, these directions
have surface measure $\gtrsim_k |D|$. By \eqref{eq:KM} and
\eqref{eq:fubini},
\[
 \tau^N|D|\lesssim_k [\log(2/\delta)]^{2(N-1)}|\mathcal U|
 \lesssim_k [\log(2/\delta)]^{2(N-1)}M\delta^n.
\]
Summing over the boxes gives \eqref{eq:cover}.
\end{proof}

\begin{proof}[Proof of Theorem~\ref{thm:main}]
Fix $k\ge2$. We first choose a single chart and a common time
interval. Differentiating \eqref{eq:graph} gives
$D_aX=(D_xv)^{-1}D_av_0$, so $(y,a,t)\mapsto(\Gamma(y,a,t),y)$
is a local diffeomorphism. We can thus cover the phase domain by
countably many charts of Proposition~\ref{prop:poly}. In each chart
consider all nondegenerate closed intervals $I$ with rational
endpoints. Each of the given arcs contains a subarc over one of
these intervals. By countable subadditivity, for some choice of
chart and $I$ the set
\[
 D_0=\{y\in Y:\text{ for some }a\in W,\ \Gamma(y,a,I)\subset E\}
\]
has $|D_0|^*>0$.

Given $0<\alpha<n-m/(k+1)$, it suffices to show that
$\sum_i r_i^\alpha$ has a positive lower bound independent of the
countable cover of $E$ by open balls of radii $r_i\le1/2$.
We may assume the sum is finite. Put $\delta_\ell=2^{-\ell}$,
$\ell\ge1$, and let $U_\ell$ be the union of the $M_\ell$ balls
with $\delta_\ell/2<r_i\le\delta_\ell$.

Take $\tau_\ell=c|I|\ell^{-2}$ with $c>0$ small enough that
$\sum_\ell\tau_\ell<|I|$. For $y\in D_0$ choose $a$ with
$\Gamma(y,a,I)\subset E$. Since
$\sum_\ell|\{t\in I:\Gamma(y,a,t)\in U_\ell\}|\ge |I|$,
at least one summand exceeds the corresponding $\tau_\ell$.
Thus $D_0\subset\bigcup_{\ell\ge1}\mathcal D(U_\ell,\tau_\ell)$.
By Proposition~\ref{prop:cover},
\[
 0<|D_0|^*\lesssim_{k,I}
 \sum_{\ell\ge1}\ell^{4N-2}M_\ell\delta_\ell^{n-m/(k+1)}
 \lesssim_{k,I,\alpha}\sum_i r_i^\alpha,
\]
since $\ell^{4N-2}2^{-\ell(n-m/(k+1)-\alpha)}$ is bounded.
Thus $\mathcal H^\alpha(E)>0$ and $\Hd E\ge n-m/(k+1)$.
Letting $k\to\infty$ gives $\Hd E=n$.
\end{proof}

Since the exponent of $\tau^{-1}$ in \eqref{eq:cover} grows with
$k$, this argument gives no critical curved maximal estimate in
dimension $n$.

\section*{Origin of the work and AI usage}
While reading about the Cayley--Monge--Salmon theorem in Guth's book
\cite[Chapter~13]{Guth}, the author considered several proofs and
chose to work through one based on the inviscid Burgers equation.
This suggested a connection between finite-order contact in the
curved Kakeya problem and the use of an auxiliary PDE in OpenAI's
work on local smoothing \cite{OAI}.

The main results and their proofs were developed primarily through
extensive interaction with GPT-6 Pro. ChatGPT also assisted in
drafting and revising the manuscript. The author takes full
responsibility for all mathematical statements and proofs.

\section*{Acknowledgements}

\noindent The authors are grateful to the organisers and participants of the
Advanced Seminar on Harmonic Analysis at Peking University for
providing a stimulating mathematical environment.

\end{document}